\documentclass[11pt,reqno]{amsart}
\usepackage{amsmath,amssymb,amsthm}
\usepackage[margin=1in]{geometry}
\usepackage{enumerate}
\usepackage{booktabs}
\usepackage[hidelinks]{hyperref}
\makeatletter
\@namedef{subjclassname@2020}{\textup{2020} Mathematics Subject Classification}
\makeatother
\newtheorem{theorem}{Theorem}[section]
\newtheorem{proposition}{Proposition}[section]

\newtheorem{lemma}{Lemma}[section]
\newtheorem{conjecture}{Conjecture}[section]
\theoremstyle{definition}

\theoremstyle{remark}
\newtheorem{remark}{Remark}[section]

\numberwithin{equation}{section}

\def\F{\mathbb{F}}
\def\Z{\mathbb{Z}}

\newcommand{\ord}{\operatorname{ord}}
\newcommand{\ind}{\operatorname{ind}}
\newcommand{\leg}[2]{\Bigl(\frac{#1}{#2}\Bigr)}
\newcommand{\Ls}[1]{\bigl(\tfrac{#1}{p}\bigr)}
\newcommand{\Np}{\mathcal N^{+}_p}
\newcommand{\Nm}{\mathcal N^{-}_p}
\newcommand{\Ns}{\mathcal N^{*}_p}

\begin{document}

\title[Fixed points of the discrete logarithm and coprimality]{Fixed points of the discrete logarithm, \\ and residues mod $p$ that are coprime to $p-1$}

\author[Subiksha Kannan]{Subiksha Kannan$^{1,2}$}

\author[R.Thangadurai]{R. Thangadurai$^{1,2}$}
\address[Subiksha Kannan and R. Thangadurai]{${}^{1}$ Harish-Chandra Research Institute, Chhatnag Road, Jhunsi, Prayagraj 211019, India.}
\address[Subiksha Kannan and R. Thangadurai]{${}^{2}$ Homi Bhabha National Institute, Training School Complex, Anushaktinagar, Mumbai, 400094 India.}
\author{A. Tripathi}
\address[A. Tripathi]{Department of Mathematics, Indian Institute of Technology Delhi, Hauz Khas, New Delhi - 110016, India}
\email[Subiksha Kannan]{subikshak@hri.res.in}
\email[R. Thangadurai]{thanga@hri.res.in}
\email[A. Tripathi]{aparnatripathi36@gmail.com}


\begin{abstract}
Let $p$ be an odd prime and $g$ an integer not divisible by $p$. We study the integers $m$ with $g^m\equiv m\pmod p$, the fixed points of the discrete exponential map to the base $g$.

The interesting problem concerns the range $1\leq m\leq p-1$. Here a coprimality principle applies: every $m\in[1,p-1]$ with $\gcd(m,p-1)=1$ is a fixed point for exactly one base $g$, and $g$ has the same order and the same quadratic character as $m$. Fixed points with a base of a prescribed type therefore come from elements of that type which are coprime to $p-1$.

We count such elements. Let $\Np$ and $\Nm$ be the numbers of quadratic residues and non-residues in $[1,p-1]$ coprime to $p-1$. We give an exact formula for $\Np-\Nm$ as a M\"obius-weighted sum of incomplete Legendre sums, with closed forms in terms of the class number $h(-p)$ when $p=2r+1$, and with $\Np=\Nm$ when $p=4r+1$ ($r>3$ prime). For quadratic non-residues that are not primitive roots (QNRNPs), we prove an explicit criterion for the existence of a QNRNP $g$ with $1<g<p-1$ and $\gcd(g,p-1)=1$. We also show that every exception with $p-1=2^kr$, $k\geq2$, satisfies $p<2^{2k+1}$, and that the exceptions up to $x$ number $O(x/(\log x)^2)$.

As applications, a quadratic residue $g\neq1$ with a fixed point in $[1,p-1]$ exists for every prime $p\notin\{3,5,13\}$, by an elementary argument based on Bonse's inequality. A QNRNP base with such a fixed point does not exist when $p$ is a Fermat prime, a safe prime, or $p=19$  and it exists   for almost all primes.
\end{abstract}

\maketitle

\section{Introduction}\label{sec:intro}

\subsection{The fixed-point problem}
Let $p$ be an odd prime. The multiplicative group $\F_p^\times$ is cyclic of order $p-1$, and its generators are the \emph{primitive roots} modulo $p$. For a primitive root $g$, the discrete exponential map $x\mapsto g^x\bmod p$ is a bijection from $\{1,\ldots,p-1\}$ onto itself. Its inverse is the discrete logarithm $\log_g$. The presumed difficulty of computing $\log_g$ underlies the Diffie--Hellman key exchange, the ElGamal cryptosystem and signature scheme, and the Blum--Micali pseudorandom generator, which iterates $x\mapsto g^x\bmod p$. It is therefore natural to ask how the map $x\mapsto g^x$ interacts with the identity map on $\{1,\ldots,p-1\}$. In particular one asks for its \emph{fixed points}, the integers $m$ with
\begin{equation}\label{eq:fixed}
g^m\equiv m\pmod p,\qquad 1\leq m\leq p-1 .
\end{equation}
A fixed point of an iterated map is a cycle of length one. For a generator such as the Blum--Micali generator, fixed points and short cycles are undesirable, and their number has been studied heuristically and rigorously by Holden and Moree \cite{HM}.

Brizolis asked whether, for every prime $p>3$, there is a primitive root $g$ such that \eqref{eq:fixed} has a solution; see Guy \cite[F9]{Guy}. The answer is yes. Zhang \cite{Zhang} and, independently, Cobeli and Zaharescu \cite{CZ} proved this for all sufficiently large $p$. Campbell and Pomerance made the bound explicit, and the proof was completed for all $p>3$ by Levin, Pomerance and Soundararajan \cite{LPS}. Two features of these proofs are the starting point of the present paper.

First, \eqref{eq:fixed} is easy to solve once $m$ is allowed to be any natural number. The exponent $g^m$ depends only on $m\bmod(p-1)$ and the right-hand side only on $m\bmod p$. The Chinese remainder theorem then describes all solutions explicitly (Remark \ref{thm:allN}). For a primitive root $g$ there are exactly $p-1$ solution classes modulo $p(p-1)$, so the interval $[1,p-1]$ is expected to contain about one solution. This expectation can fail: for $p=5$ and $g=3$ the solutions are $m\equiv7,13,14,16\pmod{20}$, and none of them lies in $[1,4]$. The problem \eqref{eq:fixed} is therefore a genuine problem about the distribution of these classes, and it is natural to allow $g$ to vary.

Second, once $g$ is allowed to vary, the problem reduces to a coprimality question. If $m\in[1,p-1]$ satisfies $\gcd(m,p-1)=1$, then $x\mapsto x^m$ is a permutation of $\F_p^\times$. Hence there is exactly one $g$ with $g^m\equiv m$, namely $g=m^y$ with $my\equiv1\pmod{p-1}$. This $g$ has the same multiplicative order as $m$, and the same Legendre symbol, because $y$ is odd. So:

\begin{quote}
\emph{every element of $[1,p-1]$ coprime to $p-1$ and of a given type (quadratic residue, quadratic non-residue, primitive root, or QNRNP) is a fixed point of the discrete logarithm to a base of the same type.}
\end{quote}

Brizolis' question for primitive roots is thus reduced to finding a primitive root $m\in[1,p-1]$ with $\gcd(m,p-1)=1$, and this is exactly what \cite{LPS} proves. For other kinds of base one needs to count the quadratic residues, the quadratic non-residues, and the quadratic non-residues that are not primitive roots in $[1,p-1]$ that are coprime to $p-1$. In this paper, we  carry out these counts and applies them to \eqref{eq:fixed}.

\subsection{Coprimality problems}
Since every primitive root is a quadratic non-residue,  we have there are
$$
\beta_0(p-1)=\frac{p-1}{2}-\phi(p-1)
$$
quadratic non-residues modulo $p$ which are not primitive roots. Following Gun, Ramakrishnan, Sahu and Thangadurai \cite{GRST}, we call them \emph{QNRNPs}. QNRNPs exist if and only if $p$ is not a Fermat prime. Their distribution has been studied in \cite{GRST,GLRST,LST,JT}. Chattopadhyay, Roy, Sarkar and Thangadurai \cite{CRST} proved the following QNRNP analogue of the coprimality statement behind Brizolis' problem.

\begin{theorem}[{\cite[Theorem~2]{CRST}}]\label{thm:CRST}
Let $q\geq1$ be an integer and $\varepsilon\in[\frac1{11},\frac12)$. Let $p$ be a prime with $p\equiv1\pmod q$,
$$
\log\log p>\frac{\log 6.83}{\frac12-\varepsilon}\qquad\text{and}\qquad \frac{\phi(p-1)}{p-1}\leq\frac12-\varepsilon .
$$
Then there is a QNRNP $g$ modulo $p$ with $1<g<p-1$ and $\gcd\bigl(g,\frac{p-1}{q}\bigr)=1$.
\end{theorem}

The case $q=1$ is the strongest, since $\gcd(g,p-1)=1$ implies $\gcd(g,(p-1)/q)=1$ for every $q\mid p-1$. The hypotheses force $p>\exp(e^{4.69})$ and keep $\phi(p-1)/(p-1)$ away from $\frac12$.

\subsection{Notation}
Throughout, $p$ is an odd prime, $\Ls m$ is the Legendre symbol, $\omega(n)$ is the number of distinct prime factors of $n$, and $h(-p)$ is the class number of $\mathbb Q(\sqrt{-p})$. We put
\begin{align*}
\Np&=\#\bigl\{1\leq g\leq p-1:\ \gcd(g,p-1)=1,\ \Ls g=1\bigr\},\\
\Nm&=\#\bigl\{1\leq g\leq p-1:\ \gcd(g,p-1)=1,\ \Ls g=-1\bigr\},\\
\Ns&=\#\bigl\{1<g<p-1:\ \gcd(g,p-1)=1,\ g\text{ is a QNRNP modulo }p\bigr\}.
\end{align*}
Thus $\Np+\Nm=\phi(p-1)$. Let
$$
S_p=\Np-\Nm=\sum_{\substack{1\leq m\leq p-1\\ \gcd(m,p-1)=1}}\Ls m 
,$$
 for $d|(p-1)$, we let 
$$
T_p(d)=\sum_{1\leq m\leq (p-1)/d}\Ls m\quad(d\mid (p-1)),
$$
and $\displaystyle\sigma_j=\sum_{1\leq m\leq 2^j}\Ls m$ for $j\geq0$. A prime $p=2r+1$ with $r$ an odd prime is called a \emph{safe prime}.

\subsection{Main results} We start with the remark and then state the main results. 


\begin{remark}\label{thm:allN}
Let $g$ be an integer with $p\nmid g$, and let $d=\ord_p(g)$. Fix integers $\bar p$ and $\bar d$ with $p\bar p\equiv1\pmod d$ and $d\bar d\equiv1\pmod p$. Then the natural numbers $m$ with $g^m\equiv m\pmod p$ are exactly those with
$$
m\equiv r\,p\,\bar p+g^r\,d\,\bar d\pmod{pd}\qquad\text{for some } r\in\{0,1,\ldots,d-1\}.
$$
These are $d$ distinct residue classes modulo $pd$, and none of them is divisible by $p$. In particular, if $g$ is a primitive root, the solutions are
$$
m\equiv pr-(p-1)g^r\pmod{p(p-1)},\qquad 0\leq r\leq p-2,
$$
and they have natural density $1/p$. (We omit the proof here).
\end{remark}

\begin{theorem}\label{thm:transfer}
Let $m\in[1,p-1]$ and $e=\gcd(m,p-1)$.
\begin{enumerate}[\rm(a)]
\item If $\displaystyle m^{\frac{p-1}e} \equiv 1\pmod{p}$, then the number of $g\in\F_p^\times$ with $g^m\equiv m\pmod p$ is $e$;  and it is $0$ otherwise.
\item If $e=1$, the unique such $g$ is $g\equiv m^{y}\pmod{p}$, where $my\equiv1\pmod{p-1}$. Moreover $\ord_p(g)=\ord_p(m)$ and $\displaystyle\Ls g=\Ls m$. In particular, $g$ is a quadratic residue, a quadratic non-residue, a primitive root, or a QNRNP if and only if $m$ is.
\end{enumerate}
\end{theorem}

For a set $\mathcal C\subseteq\F_p^\times$, let $F_{\mathcal C}(p)$ be the number of pairs $(g,m)$ with $g\in\mathcal C$, $1\leq m\leq p-1$ and $g^m\equiv m\pmod p$. Theorem \ref{thm:transfer}(b) gives
\begin{equation}\label{eq:FC}
F_{\mathcal C}(p)\ \geq\ \#\{m\in[1,p-1]:\ \gcd(m,p-1)=1,\ m\in\mathcal C\}
\end{equation}
for each of the four classes $\mathcal C$ above. The coprimality counts $\Np$, $\Nm$, $\Ns$ therefore bound the number of fixed points from below.


\begin{theorem}\label{thm:QR}
Let $p$ be an odd prime.
\begin{enumerate}[\rm(a)]
\item \emph{(Exact formula.)} $\Np=\frac12(\phi(p-1)+S_p)$ and $\Nm=\frac12(\phi(p-1)-S_p)$, where
$$
S_p=\sum_{\substack{d\mid(p-1)\\ d\geq2}}\mu(d)\Ls d\,T_p(d).
$$
Moreover, $T_p(2)=0$ if $p\equiv1\pmod4$, and $\displaystyle T_p(2)=(2-\Ls2)h(-p)$ if $p\equiv3\pmod4$ and $p>3$.
\item \emph{(Estimate.)} Let $\mathcal D_p$ be the set of squarefree divisors $d\geq2$ of $p-1$, with $d=2$ removed if $p\equiv1\pmod4$. Then
$$
\Bigl|\Np-\frac{\phi(p-1)}2\Bigr|=\Bigl|\Nm-\frac{\phi(p-1)}2\Bigr|\leq\frac12\sum_{d\in\mathcal D_p}\min\Bigl(\frac{p-1}d,\sqrt p\log p\Bigr)<\frac{2^{\omega(p-1)}}2\sqrt p\log p .
$$
In particular, $\Np\sim\Nm\sim\phi(p-1)/2$ as $p\to\infty$.
\item \emph{(Safe primes.)} If $p=2r+1$ with $r$ an odd prime, then $S_p=(1-2\Ls2)h(-p)+\Ls2$.
\item \emph{(The case $p=2^kr+1$.)} If $p=2^kr+1$ with $k\geq2$ and $r$ an odd prime, then
\[
S_p=\Ls2^k\bigl(\Ls2\sigma_{k-1}-\sigma_k\bigr),\qquad |S_p|\leq2^{k-1}.
\]
In particular, $\Np=\Nm=r-1$ when $p=4r+1$ with $r>3$, and $S_p=-\bigl(\leg p5+\leg p7\bigr)$ when $p=8r+1$ with $r>3$.
\end{enumerate}
\end{theorem}


There are three families of primes with $\Ns=0$ (Proposition \ref{prop:exceptions}). There are no QNRNPs modulo a Fermat prime. Modulo a safe prime the only QNRNP is $-1\equiv p-1$, which is excluded by $g<p-1$. Finally, $\Ns=0$ for $p=19$.

\begin{conjecture}\label{conj:main}
Let $p\geq5$ be a prime which is not a Fermat prime, not a safe prime, and not $19$. Then $\Ns\geq1$.
\end{conjecture}

\begin{theorem}\label{thm:QNRNP}
Let $p\geq5$ be a prime.
\begin{enumerate}[\rm(a)]
\item \emph{(Analytic criterion.)}
$$
\Ns\ \geq\ \frac{\phi(p-1)}{p-1}\Bigl(\beta_0(p-1)-\Bigl(\frac{p-1}{2\phi(p-1)}+2^{\omega(p-1)}-3\Bigr)2^{\omega(p-1)}\sqrt p\,\log p\Bigr).
$$
In particular, $\Ns\geq1$ whenever
\begin{equation}\label{eq:crit}
\beta_0(p-1)\ \geq\ \tfrac32\,4^{\omega(p-1)}\sqrt p\,\log p .
\end{equation}
This holds if the least odd prime factor $r$ of $p-1$ satisfies $\displaystyle r\leq \frac{p-1}{3\cdot4^{\omega(p-1)}\sqrt p\log p}$, and it contains Theorem \ref{thm:CRST}.
\item \emph{(The case $p-1=2^kr$.)} If $p-1=2^kr$ with $k\geq2$ and $r$ an odd prime, and $\Ns=0$, then $p<2^{2k+1}$. In particular, Conjecture \ref{conj:main} holds for all primes $p=4r+1$.
\item \emph{(Almost all primes.)} The number of primes $p\leq x$ with $\Ns=0$ is $\displaystyle O\left(\frac x{(\log x)^2}\right)$. More precisely, there is a set $\mathcal E$ of primes with $\#(\mathcal E\cap[1,x])=O(\sqrt x)$ such that every prime $p\notin\mathcal E$ with $\Ns=0$ is a Fermat prime, or a safe prime, or satisfies
$$
p-1=2^krs,\qquad r\neq s\text{ primes},\qquad r,s>p^{2/5},\qquad 2^k<10^4(\log p)^2 .
$$
\end{enumerate}
\end{theorem}

Now, we record the fixed points with a prescribed type of base. 

\begin{theorem}\label{thm:fixedtypes}
Let $p$ be an odd prime.
\begin{enumerate}[\rm(a)]
\item \emph{(Quadratic residue bases.)} There are a quadratic residue $g\not\equiv1\pmod p$ and an integer $m\in[1,p-1]$ with $g^m\equiv m\pmod p$ if and only if $p\notin\{3,5,13\}$. For $p>49$ one can take $m=q^2$ and $g\equiv q^{2y}$, where $q$ is the least prime not dividing $p-1$ and $q^2y\equiv1\pmod{p-1}$. Moreover, the number of such pairs $(g,m)$ is at least $\Np-1$.
\item \emph{(Quadratic non-residue bases.)} For every prime $p\geq5$ there are a quadratic non-residue $g$ and $m\in[1,p-1]$ with $g^m\equiv m\pmod p$. The number of such pairs is at least $\Nm\geq1$.
\item \emph{(QNRNP bases.)} If $p$ is a Fermat prime, a safe prime, or $p=19$, there is no QNRNP $g$ with a fixed point $m\in[1,p-1]$. If $\Ns\geq1$, there is one; indeed there are at least $\Ns$ pairs $(g,m)$ with $g$ a QNRNP, $1<m<p-1$ and $g^m\equiv m\pmod p$. Consequently such a pair exists for every prime 
other than the Fermat primes, the safe primes and $19$, for every prime satisfying \eqref{eq:crit}, 
and for all primes outside a set of size $O(x/(\log x)^2)$.
\end{enumerate}
\end{theorem}

Theorem \ref{thm:fixedtypes} and Conjecture \ref{conj:main} suggest the following fixed-point form of the conjecture, which by Theorem \ref{thm:fixedtypes}(c) follows from Conjecture \ref{conj:main}.

\begin{conjecture}\label{conj:fixed}
For every prime $p\geq5$ which is not a Fermat prime, not a safe prime and not $19$, there are a QNRNP $g$ and an integer $m\in[1,p-1]$ with $g^m\equiv m\pmod p$.
\end{conjecture}


\subsection*{Organisation}
Section \ref{sec:prelim} collects the tools: the structure of $\F_p^\times$, character sums, the P\'olya--Vinogradov inequality, Dirichlet's class number formula, Robin's bound for $\omega(n)$, an upper-bound sieve, and Bonse's inequality. Section \ref{sec:fixedproofs} proves 
Theorem \ref{thm:transfer}. Section \ref{sec:QRproofs} proves Theorem \ref{thm:QR}, and Section \ref{sec:QNRNPa}  prove Theorem \ref{thm:QNRNP}. Section \ref{sec:fixedtypes} proves Theorem \ref{thm:fixedtypes}, and 
Section \ref{sec:remarks} contains concluding remarks.

\section{Preliminaries}\label{sec:prelim}

Throughout, $\gamma$ is a fixed primitive root modulo $p$. Every integer $m$ with $p\nmid m$ satisfies $m\equiv\gamma^{a}\pmod p$ for a unique $a\in\{0,\ldots,p-2\}$, which we call the index of $m$ and denote $\ind(m)$. We write $\nu_2(x)$ for the exponent of $2$ in a non-zero integer $x$.

\subsection{The group $\F_p^\times$}

The following lemma is a basic result. 
\begin{lemma}\label{lem:qnrnp}
Let $p\nmid m$ and $a=\ind(m)$.
\begin{enumerate}[\rm(i)]
\item $\ord(m)=(p-1)/\gcd(a,p-1)$.
\item $m$ is a quadratic non-residue if and only if $a$ is odd, if and only if $\nu_2(\ord(m))=\nu_2(n)$.
\item $m$ is a primitive root if and only if $\gcd(a,p-1)=1$.
\item $m$ is a QNRNP if and only if $a$ is odd and $\gcd(a,p-1)>1$, if and only if $\nu_2(\ord(m))=\nu_2(p-1)$ and $\ord(m)<p-1$.
\item The number of QNRNPs modulo $p$ is $\beta_0(p-1)=\frac {p-1}2-\phi(p-1)$.
\end{enumerate}
\end{lemma}


\begin{lemma}\label{lem:power}
Let $m$ be an integer and $e=\gcd(m,p-1)$. The map $x\mapsto x^m$ on $\F_p^\times$ is $e$-to-one, and its image is the subgroup of $e$-th powers, $\{u:\ u^{(p-1)/e}=1\}$. If $e=1$ and $my\equiv1\pmod {p-1}$, its inverse is $x\mapsto x^y$, and $\ord(x^m)=\ord(x)$ for every $x$.
\end{lemma}

\begin{proof}
In terms of indices, the map is $a\mapsto ma$ on $\Z/(p-1)\Z$. Its kernel has $e$ elements and its image is $e\Z/(p-1)\Z$. The subgroup $e\Z/(p-1)\Z$ corresponds to the elements $u$ with $u^{(p-1)/e}=1$. If $e=1$, then $a\mapsto ma$ is a bijection with inverse $a\mapsto ya$, and $\gcd(ma,p-1)=\gcd(a,p-1)$.
\end{proof}

\begin{lemma}\label{lem:beta}
Write $p-1=2^km$ with $m$ odd. Then $\beta_0(p-1)=2^{k-1}(m-\phi(m))$. If $m>1$ and $r$ is the least prime factor of $m$, then $\beta_0(p-1)\geq (p-1)/(2r)$.
\end{lemma}

\begin{proof}
We have $\phi(p-1)=2^{k-1}\phi(m)$ and $\phi(m)\leq m(1-\frac1r)$.
\end{proof}

\begin{lemma}\label{lem:roots}
Let $p\equiv1\pmod{2^k}$ with $k\geq2$, and let $\zeta$ have order $2^k$ modulo $p$. The elements of order $2^k$ are the $\zeta^e$ with $e$ odd, and this set is closed under $x\mapsto-x$ and $x\mapsto x^{-1}$. The representatives of $x$ and $-x$ in $[1,p-1]$ add up to $p$, so exactly one of them is odd.
\end{lemma}

\begin{proof}
We have $-1=\zeta^{2^{k-1}}$ and $\zeta^{-e}=\zeta^{2^k-e}$, and the exponents $e+2^{k-1}$ and $2^k-e$ are odd because $k\geq2$.
\end{proof}

\subsection{Characters and indicator functions}
The Dirichlet characters modulo $p$ form a cyclic group of order $p-1$. We denote the principal character by $\chi_0$ and the Legendre symbol by $\eta$; it is the unique character of order $2$. For $d\mid (p-1)$ there are $\phi(d)$ characters of order $d$.

\begin{lemma}\label{lem:legendre}
\begin{enumerate}[\rm(i)]
\item $\eta$ is completely multiplicative, and $\displaystyle\sum_{m=1}^{p-1}\Ls m=0$.
\item $\Ls{-1}=(-1)^{(p-1)/2}$ and $\Ls2=(-1)^{(p^2-1)/8}$.
\item If $q\neq p$ is an odd prime and $p\equiv1\pmod4$, then $\leg qp=\leg pq$.
\item If $p\nmid a$, then $\leg{a^{-1}}p=\Ls a$.
\end{enumerate}
\end{lemma}

\begin{lemma}\label{lem:indicators}
For every integer $m$ with $p\nmid m$:
\begin{enumerate}[\rm(i)]
\item $\frac12(1+\eta(m))$ and $\frac12(1-\eta(m))$ are the indicators of quadratic residues and of non-residues, respectively;
\item \emph{(Vinogradov's formula)} the indicator $\rho(m)$ of primitive roots is
$$
\rho(m)=\frac{\phi(p-1)}{p-1}\sum_{d\mid (p-1)}\frac{\mu(d)}{\phi(d)}\sum_{\ord\chi=d}\chi(m);
$$
\item the indicator of QNRNPs is $f(m)=\frac12(1-\eta(m))-\rho(m)$.
\end{enumerate}
\end{lemma}

\begin{proof}
Part (i) is Euler's criterion. For (ii), let $a=\ind(m)$. Summing over the $d$ characters with $\chi^d=\chi_0$, we have $\displaystyle\frac1d\sum_{\chi^d=\chi_0}\chi(m)=1$ if $d\mid a$ and $0$ otherwise. By Lemma \ref{lem:qnrnp}(iii),
$$
\rho(m)=\sum_{d\mid\gcd(a,p-1)}\mu(d)=\sum_{d\mid(p-1)}\frac{\mu(d)}d\sum_{\chi^d=\chi_0}\chi(m).
$$
A character of exact order $e$ occurs here with coefficient $\displaystyle c_e=\sum_{d\mid (p-1),\,e\mid d}\frac{\mu(d)}d$. This is $0$ if $e$ is not squarefree. If $e$ is squarefree, writing $d=ed'$ with $\gcd(d',e)=1$ gives
$$
c_e=\frac{\mu(e)}e\prod_{\ell\mid (p-1),\ \ell\nmid e}\Bigl(1-\frac1\ell\Bigr)=\frac{\phi(p-1)}{p-1}\cdot\frac{\mu(e)}{\phi(e)} .
$$
Part (iii) holds because every primitive root is a non-residue.
\end{proof}

\subsection{Character sums}

\begin{lemma}[P\'olya--Vinogradov]\label{lem:PV}
For every non-principal character $\chi$ modulo $p$ and every real $x\geq1$, 
$$
\left|\sum_{1\leq m\leq x}\chi(m)\right|<\sqrt p\log p.
$$
\end{lemma}

\begin{proof}
Non-principal characters modulo a prime are primitive; see \cite[Chapter~8]{Ap}.
\end{proof}

Let $\mathcal M=\{1\leq m\leq p-1 : \gcd(m,p-1)=1\}$ and $\displaystyle S(\chi)=\sum_{m\in\mathcal M}\chi(m)$.

\begin{lemma}\label{lem:Schi}
$S(\chi_0)=\phi(p-1)$, and
$$
S(\chi)=\sum_{d\mid (p-1)}\mu(d)\chi(d)\sum_{m'\leq (p-1)/d}\chi(m')
$$
for every $\chi$. Consequently $|S(\chi)|<2^{\omega(p-1)}\sqrt p\log p$ for $\chi\neq\chi_0$.
\end{lemma}

\begin{proof}
Detect $\gcd(m,p-1)=1$ by $\displaystyle\sum_{d\mid\gcd(m,p-1)}\mu(d)$, write $m=dm'$, and use complete multiplicativity. For $\chi\neq\chi_0$, apply Lemma \ref{lem:PV} to each of the $2^{\omega(p-1)}$ squarefree $d$.
\end{proof}

\begin{lemma}[Dirichlet]\label{lem:dirichlet}
If $p\equiv1\pmod4$, then $\displaystyle \sum_{m\leq(p-1)/2}\Ls m=0$. If $p\equiv3\pmod4$ and $p>3$, then $\displaystyle\sum_{m\leq(p-1)/2}\Ls m=(2-\Ls2)h(-p)$.
\end{lemma}

\begin{proof}
If $p\equiv1\pmod4$, then $\leg{p-m}p=\Ls m$, and hence the half-sum is half of the complete sum, which is $0$. The second statement is a classical consequence of the class number formula; see \cite{Berndt} or \cite[Chapter~6]{Davenport}.
\end{proof}

\subsection{Arithmetic estimates}

\begin{proposition}\label{prop:identity} We have
$$
\Ns=\frac{\phi(p-1)}{p-1}\,\beta_0(p-1)-\frac{\beta_0(p-1)}{p-1}\,S(\eta)-\frac{\phi(p-1)}{p-1}\sum_{\substack{d\mid (p-1)\\ d>2}}\frac{\mu(d)}{\phi(d)}\sum_{\ord\chi=d}S(\chi).
$$
\end{proposition}

\begin{proof}
First, $\displaystyle \Ns=\sum_{m\in\mathcal M}f(m)$, because $m=1$ is a residue and $m=p-1$ is not coprime to $n$. By Lemma \ref{lem:indicators}(iii),
$$
\Ns=\frac{\phi(p-1)}2-\frac12S(\eta)-\frac{\phi(p-1)}{p-1}\sum_{d\mid (p-1)}\frac{\mu(d)}{\phi(d)}\sum_{\ord\chi=d}S(\chi).
$$
The term $d=1$ is $S(\chi_0)=\phi(p-1)$, and the term $d=2$ is $-S(\eta)$. Collecting terms, and using $\displaystyle \frac12-\frac{\phi(p-1)}{p-1}=\frac{\beta_0(p-1)}{p-1}$, gives the identity.
\end{proof}

Note that the Legendre symbol occurs twice, once in the indicator of non-residues and once in Vinogradov's formula. The two occurrences partly cancel, which is why the coefficient $\beta_0(p-1)/(p-1)$ of $S(\eta)$ is small.

\begin{lemma}[Robin \cite{Robin}]\label{lem:robin}
For $n\geq3$,
\[
\omega(n)\leq1.3841\,\frac{\log n}{\log\log n}.
\]
Hence $4^{\omega(p-1)}\leq p^{1.9188/\log\log p}$ for every prime $p\geq17$.
\end{lemma}

\begin{lemma}[Upper-bound sieve]\label{lem:sieve}
There is an absolute constant $C$ such that, for every even $a\geq2$ and $X\geq2$,
\[
\#\{\ell\leq X:\ \ell\text{ and }a\ell+1\text{ both prime}\}\leq C\,\frac{a}{\phi(a)}\cdot\frac X{(\log X)^2}.
\]
\end{lemma}

\begin{proof}
This is a special case of \cite[Theorem~3.12]{HR}, uniform in $a$; with $b=1$ the dependence on $a$ is at most a constant multiple of $a/\phi(a)$.
\end{proof}

\begin{lemma}[Bonse \cite{Bonse}]\label{lem:bonse}
If $p_1<p_2<\cdots$ are the primes and $j\geq4$, then $p_1p_2\cdots p_j>p_{j+1}^2$.
\end{lemma}

\begin{theorem}[Levin--Pomerance--Soundararajan \cite{LPS}]\label{thm:LPS}
For every prime $p\geq5$ there is a primitive root $m$ modulo $p$ with $1\leq m\leq p-1$ and $\gcd(m,p-1)=1$.
\end{theorem}

\begin{proposition}\label{prop:exceptions}
Let $p\geq5$ be a prime.
\begin{enumerate}[\rm(a)]
\item If $p$ is a Fermat prime, there is no QNRNP modulo $p$.
\item If $p=2r+1$ is a safe prime, the only QNRNP modulo $p$ is $-1$.
\item If $p=19$, the QNRNPs are $8$, $12$ and $18$.
\end{enumerate}
In all three cases $\Ns=0$.
\end{proposition}

\begin{proof}
(a) $\beta_0(2^k)=0$. (b) The orders are $1,2,r,2r$, and a QNRNP has even order less than $2r$, so its order is $2$. (c) $n=2\cdot3^2$, and the QNRNPs have order $2$ or $6$. With the primitive root $2$, they are $2^9\equiv18$, $2^3=8$ and $2^{15}\equiv12$. Neither $8$ nor $12$ is coprime to $18$.
\end{proof}

\section{Fixed points: proofs of Theorem \ref{thm:transfer}} 
 \label{sec:fixedproofs}

%


\begin{proof}[Proof of Theorem \ref{thm:transfer}]
(a) We need the number of $g$ with $g^m=m$ in $\F_p^\times$. By Lemma \ref{lem:power}, $x\mapsto x^m$ is $e$-to-one onto the subgroup $\{u: u^{(p-1)/e}=1\}$. Hence the number of preimages of $m$ is $e$ if $m^{(p-1)/e}=1$, and $0$ otherwise.

(b) If $e=1$, the map $x\mapsto x^m$ is a bijection with inverse $x\mapsto x^y$. So the unique $g$ is $m^y$, and $\ord(g)=\ord(m)$ by Lemma \ref{lem:power}. Since $my\equiv1\pmod n$ and $p-1$ is even, $y$ is odd, and hence $\displaystyle \Ls g=\Ls m^y=\Ls m$. The four classes are defined by the order and the Legendre symbol (Lemma \ref{lem:qnrnp}), so membership in each class is preserved.
\end{proof}

\begin{proof}[Proof of \eqref{eq:FC}]
Distinct $m$ give distinct pairs $(g,m)$. By Theorem \ref{thm:transfer}(b), each $m\in\mathcal C$ coprime to $p-1$ gives a pair with $g\in\mathcal C$.
\end{proof}

\section{Residues and non-residues coprime to $p-1$: proof of Theorem \ref{thm:QR}}\label{sec:QRproofs}

\begin{proof}[Proof of Theorem \ref{thm:QR}(a)]
By Lemma \ref{lem:indicators}(i),
$$
\Np=\sum_{m\in\mathcal M}\tfrac12\bigl(1+\Ls m\bigr)=\tfrac12\bigl(\phi(p-1)+S_p\bigr),\qquad \Nm=\sum_{m\in\mathcal M}\tfrac12\bigl(1-\Ls m\bigr)=\tfrac12\bigl(\phi(p-1)-S_p\bigr).
$$
By Lemma \ref{lem:Schi} with $\chi=\eta$, $\displaystyle S_p=S(\eta)=\sum_{d\mid (p-1)}\mu(d)\Ls d\,T_p(d)$. The term $d=1$ vanishes because $\displaystyle T_p(1)=\sum_{m=1}^{p-1}\Ls m=0$. The statement about $T_p(2)$ is Lemma \ref{lem:dirichlet}.
\end{proof}

\begin{proof}[Proof of Theorem \ref{thm:QR}(b)]
Only squarefree $d$ contribute, and the term $d=2$ vanishes when $p\equiv1\pmod4$. For each $d\in\mathcal D_p$ we have $|T_p(d)|\leq\min((p-1)/d,\sqrt p\log p)$, by the trivial bound and Lemma \ref{lem:PV}. Since $|\mathcal D_p|<2^{\omega(p-1)}$, the estimate follows. Finally, $\phi(p-1)\gg p-1/\log\log p$ while $2^{\omega(p-1)}\sqrt p\log p=p^{1/2+o(1)}$.
\end{proof}

For (c) and (d) let $p=2^kr+1$ with $k\geq1$ and $r$ an odd prime. The squarefree divisors $d\geq2$ of $p-1$ are $2$, $r$, $2r$, and $(p-1)/r=2^k$, $(p-1)/(2r)=2^{k-1}$. Hence
\begin{equation}\label{eq:three}
S_p=-\Ls2T_p(2)-\Ls r\,\sigma_k+\Ls{2r}\sigma_{k-1}.
\end{equation}
Since $2^kr\equiv-1\pmod p$, we have $r\equiv-(2^k)^{-1}$, and Lemma \ref{lem:legendre}(iv) gives
\begin{equation}\label{eq:legr}
\Ls r=\Ls{-1}\Ls2^k,\qquad \Ls{2r}=\Ls{-1}\Ls2^{k+1}.
\end{equation}

\begin{proof}[Proof of Theorem \ref{thm:QR}(c)]
Here $k=1$, $p\equiv3\pmod4$, $\Ls{-1}=-1$, $p\geq7$, and $T_p(2)=(2-\Ls2)h(-p)$. We have $\sigma_1=1+\Ls2$ and $\sigma_0=1$, and by \eqref{eq:legr}, $\Ls r=-\Ls2$ and $\Ls{2r}=-1$. Substituting into \eqref{eq:three} gives
$$
S_p=-\Ls2\bigl(2-\Ls2\bigr)h(-p)+\Ls2\bigl(1+\Ls2\bigr)-1=\bigl(1-2\Ls2\bigr)h(-p)+\Ls2.\qedhere
$$
\end{proof}

\begin{proof}[Proof of Theorem \ref{thm:QR}(d)]
Since $k\geq2$, we have $p\equiv1\pmod4$, so $T_p(2)=0$ and $\Ls{-1}=1$. Equation \eqref{eq:three} becomes $S_p=\Ls2^k(\Ls2\sigma_{k-1}-\sigma_k)$.

If $k=2$, then $p\equiv5\pmod8$, so $\Ls2=-1$ and $S_p=-\sigma_1-\sigma_2=-1-\Ls3$. If moreover $r>3$, then $r\equiv1\pmod3$ (otherwise $3\mid4r+1$), so $p\equiv2\pmod3$. By reciprocity $\Ls3=\leg p3=-1$, so $S_p=0$ and $\Np=\Nm=\phi(4r)/2=r-1$.

If $k\geq3$, then $p\equiv1\pmod8$, so $\Ls2=1$ and $\displaystyle S_p=-\sum_{2^{k-1}<m\leq2^k}\Ls m$, a sum of $2^{k-1}$ terms. For $k=3$ and $r>3$ we have $r\equiv2\pmod3$, so $\Ls3=-1$, $\Ls6=\Ls3$ and $\Ls8=1$. By reciprocity, $S_p=-(\leg p5+\leg p7)$.

In all cases $|S_p|\leq2^{k-1}$.
\end{proof}

\section{Proof of Theorem \ref{thm:QNRNP}}\label{sec:QNRNPa}

\begin{proof}[Proof of Theorem \ref{thm:QNRNP}(a)]
Put $\Delta=2^{\omega(p-1)}\sqrt p\log p$. By Lemma \ref{lem:Schi}, $|S(\chi)|<\Delta$ for $\chi\neq\chi_0$. Each squarefree $d$ contributes at most $\Delta$, and there are $2^{\omega(n)}-2$ squarefree divisors $d>2$. Hence
$$
\Bigl|\Ns-\frac{\phi(p-1)}{p-1}\beta_0(p-1)\Bigr|\leq\frac{\phi(p-1)}{p-1}\,\Delta\Bigl(\frac{\beta_0(p-1)}{\phi(p-1)}+2^{\omega(p-1)}-2\Bigr),
$$
and $\displaystyle\frac{\beta_0(p-1)}{\phi(p-1)}=\frac{p-1}{2\phi(p-1)}-1$. Since $\displaystyle \frac{p-1}{2\phi(p-1)}=\prod_{\ell\mid (p-1),\ \ell\text{ odd}}\frac{\ell}{\ell-1}\leq\left(\frac32\right)^{\omega(p-1)-1}\leq2^{\omega(p-1)-1}$, the bracket is less than $\frac32\,2^{\omega(p-1)}$. Hence \eqref{eq:crit} gives $\Ns>0$.

If $r$ is the least odd prime factor of $p-1$, then $\displaystyle\beta_0(p-1)\geq \frac{p-1}{2r}$ by Lemma \ref{lem:beta}.  Hence the condition $\displaystyle r\leq \frac{p-1}{3\cdot4^{\omega(p-1)}\sqrt p\log p}$ implies \eqref{eq:crit}.

For Theorem \ref{thm:CRST}, the hypothesis $\displaystyle\frac{\phi(p-1)}{p-1}\leq\frac12-\varepsilon$ means $\beta_0(p-1)\geq\varepsilon p$. By Lemma \ref{lem:robin} and the hypothesis on $\log\log p$, $\displaystyle 4^{\omega(p-1)}<p^{\frac{\log6.83}{\log\log p}}<p^{\frac12-\varepsilon}$. It therefore suffices that $\displaystyle\frac{\varepsilon p^\varepsilon}{\log p}\geq\frac32\cdot\frac p{p-1}$. With $L=\log p$, the hypothesis gives $L>109.5$. The function $u\,e^{uL}/L$ is increasing in $u$, and in $L$ for $L\geq1/u$. Hence the left-hand side is at least $\frac1{11}e^{109.5/11}/109.5>17$.
\end{proof}

\bigskip

\begin{proof}[Proof of Theorem \ref{thm:QNRNP}(b)]
Let $p-1=2^kr$ with $k\geq2$, and suppose $\Ns=0$. Note that an element $x\not\equiv0$ is a quadratic non-residue if and only if $\nu_2(\operatorname{ord}x)=k$. Therefore, the divisors $d$ of $p-1$ with $\nu_2(d)=k$ are $2^k$ and $p-1$. Hence the QNRNPs are exactly the elements of order $2^k$. Fix one of them, $\zeta$. By Lemma \ref{lem:roots}, the QNRNPs come in pairs $\{x,-x\}$, each with an odd representative $t\in[1,p-1]$. None of them is $1$ or $p-1$.

 Let $t\in[1,p-1]$ be the odd representative of a pair of QNRNPs. Since $\Ns=0$, we have $\gcd(t,p-1)>1$. As $t$ is odd, $\gcd(t,2^kr)=\gcd(t,r)$, and since $r$ is prime this means $r\mid t.$
Write $t=jr$. Then
\begin{itemize}
\item $j$ is odd, because $t$ and $r$ are odd;
\item $j\geq1$, because $t\geq1$;
\item $j<2^k$, because $t\leq p-1=2^kr$ and $t\neq p-1$.   
\end{itemize}
Next we express $r$ modulo $p$. From $2^kr=p-1\equiv-1$, and since $2$ is invertible modulo $p$,
$$
r\equiv-2^{-k}\pmod p,
\qquad\text{hence}\qquad
t=jr\equiv-j\,2^{-k}\pmod p .
$$
Now let $e$ be odd. Then $\zeta^e$ has order $2^k$ and hence it is a QNRNP.  Therefore, $\zeta^e\equiv\pm t$ for the odd representative $t=jr$ of its pair. Combining this with the last congruence, there are a sign $\sigma_e\in\{\pm1\}$ and an odd integer $j_e\in[1,2^k)$ with
\begin{equation}\label{eq:key}
\zeta^e\equiv\sigma_e\,j_e\,2^{-k}\pmod p .
\end{equation}
That is, every QNRNP is, up to sign, an odd number less than $2^k$ divided by $2^k$ modulo $p$. 

Apply \eqref{eq:key} with $e=1$ and with $e'=2^k-1$. Since $\zeta^{2^k}=1$, we have $\zeta^{e'}=\zeta^{-1}$. Multiplying the two congruences,
$$
1=\zeta\cdot\zeta^{-1}\equiv\sigma_1\sigma_{e'}\,j_1j_{e'}\,2^{-2k}\pmod p .
$$
Multiplying by $2^{2k}$, and then by $\sigma_1\sigma_{e'}=\pm1$,
$$
j_1j_{e'}\equiv\sigma_1\sigma_{e'}\,2^{2k}\pmod p,
\qquad\text{that is,}\qquad
p\mid D:=j_1j_{e'}-\sigma_1\sigma_{e'}\,2^{2k}.
$$
We now look at the size of the integer $D$.
\begin{itemize}
\item \emph{$D$ is odd.} The product $j_1j_{e'}$ of two odd numbers is odd, and $2^{2k}$ is even. In particular $D\neq0$.
\item \emph{$|D|<2^{2k+1}$.} Since $1\leq j_1,j_{e'}<2^k$,
$$
|D|\leq j_1j_{e'}+2^{2k}<2^k\cdot2^k+2^{2k}=2^{2k+1}.
$$
\end{itemize}
A non-zero integer divisible by $p$ has absolute value at least $p$. Therefore
$$
p\leq|D|<2^{2k+1}.
$$
This proves the first assertion.

Let $k=2$,  and hence $p=4r+1$ with $r$ an odd prime. If $\Ns=0$,  by the above assertion, we conclude $p<2^5=32$. The primes $p<32$ of the form $4r+1$ with $r$ an odd prime are
$$
p=13\ (r=3)\qquad\text{and}\qquad p=29\ (r=7);
$$
the value $r=5$ gives $21$, which is not prime. We check both directly. The QNRNPs are the elements of order $4$, that is, the square roots of $-1$.
\begin{itemize}
\item $p=13$: $5^2=25\equiv-1$, so the elements of order $4$ are $5$ and $13-5=8$. Since $\gcd(5,12)=1$, we get $\Ns\geq1$.
\item $p=29$: $12^2=144=5\cdot29-1\equiv-1$, so the elements of order $4$ are $12$ and $29-12=17$. Since $\gcd(17,28)=1$, we get $\Ns\geq1$.
\end{itemize}
Thus,  $\Ns=0$ is impossible for these two primes, and hence for every prime $p=4r+1$ with $r$ an odd prime.  
\end{proof}
\bigskip

\begin{proof}[Proof of Theorem \ref{thm:QNRNP}(c)] 
The strategy is as follows. If $\Ns=0$, then $\beta_0(n)$ is small. This forces the odd part $m$ of $p-1$ to have very large prime factors, hence very few of them. Hence $p-1$ has one of four rigid shapes. Each shape is then counted separately: some shapes give only $O(\sqrt x)$ primes, and the others are counted by a sieve.

Let $\Ns=0$ and write $p-1= n=2^km$ with $m$ odd and let $r$ be the least prime factor of $m$. Then by Lemmas  \ref{lem:beta} and \ref{lem:robin}, we get 
$$
\frac n{2r}\leq\beta_0(n)<\frac32\,4^{\omega(n)}\sqrt p\log p,
\qquad\text{so}\qquad
r>\frac n{3\cdot4^{\omega(n)}\sqrt p\log p}.
$$
\emph{Lower bound in terms of $p$.} We have $n=p-1\geq p/2$. Moreover $t\mapsto t^{c/\log\log t}$ is increasing for large $t$, by Lemma \ref{lem:robin}, we get 
 $4^{\omega(n)}\leq p^{1.9188/\log\log p}$. Hence
$$
r>\frac{p/2}{3\,p^{1.9188/\log\log p}\sqrt p\log p}=\frac{p^{1/2-1.9188/\log\log p}}{6\log p}.
$$
\emph{Comparison with $p^{2/5}$.} Taking logarithms, the right-hand side exceeds $p^{2/5}$ as soon as
$$
\Bigl(\frac1{10}-\frac{1.9188}{\log\log p}\Bigr)\log p>\log(6\log p).
$$
As $p\to\infty$, the bracket tends to $\frac1{10}$, while $\log(6\log p)=o(\log p)$. Hence the inequality holds for all $p>P_0$, for some absolute constant $P_0$. Thus, we get $r>p^{2/5}\qquad(p>P_0)$.

We conclude that  every prime factor of $m$ is at least $r>p^{2/5}$. If $m$ had three prime factors counted with multiplicity, then  $m$ has at most two prime factors counted with multiplicity and 
$$m\in\{1,\ r,\ r^2,\ rs\},\qquad p^{2/5}<r<s,
$$
with $r$ and $s$ are primes. 

\begin{itemize}
\item \textbf{$m=1$.} Then $p=2^k+1$ is a Fermat prime.

\item \textbf{$m=r$.} If $k=1$, then $p=2r+1$ with $r$ prime, and hence $p$ is a safe prime. If $k\geq2$, part (b) applies, since $r$ is an odd prime and $\Ns=0$. It gives $2^kr+1=p<2^{2k+1}$, that is, $r<2^{k+1}$. Hence the odd prime $r$ is \emph{small compared with $2^k$}.

\item \textbf{$m=r^2$.} Then $p=2^kr^2+1$. We keep this shape as it is; it is sparse because $p-1$ is $2^k$ times a square.

\item \textbf{$m=rs$} with \textbf{$r<s$.} Then $n=2^krs$ has exactly the prime factors $2,r,s$, and hence $\omega(n)=3$. Also
$$
\beta_0(n)=\frac n2-\varphi(n)=2^{k-1}rs-2^{k-1}(r-1)(s-1)=2^{k-1}(r+s-1).
$$
By the AM--GM inequality, $r+s\geq2\sqrt{rs}=2\sqrt{n/2^k}$. Hence we get 
$$
\beta_0(n)\geq2^{k-1}\Bigl(2\sqrt{\tfrac n{2^k}}-1\Bigr)=2^{k/2}\sqrt n-2^{k-1}=2^{k/2}\sqrt n\Bigl(1-\tfrac12\sqrt{2^k/n}\Bigr).
$$
With $\omega(n)=3$, the threshold in \eqref{eq:crit} is $\frac32\cdot4^3\sqrt p\log p=96\sqrt p\log p$. Suppose $2^k\geq10^4(\log p)^2$, that is, $2^{k/2}\geq100\log p$. Since $2^k/n=1/(rs)<p^{-4/5}$ and $\sqrt n=\sqrt{p-1}$,
$$
\beta_0(n)\geq100\,\log p\,\sqrt{p-1}\,\bigl(1-\tfrac12p^{-2/5}\bigr)>96\sqrt p\log p
$$
for large $p$. Then \eqref{eq:crit} would give $\Ns\geq1$, a contradiction. Hence $2^k<10^4(\log p)^2$ in this case.
\end{itemize}

Let $\mathcal E$ be the set consisting of
\begin{enumerate}
\item[(i)] the primes $p\leq P_0$;
\item[(ii)] the primes $p=2^kr+1$ with $k\geq2$, $r$ prime and $r<2^{k+1}$;
\item[(iii)] the primes $p=2^kr^2+1$ with $k\geq1$ and $r$ prime.
\end{enumerate}
We count the elements of $\mathcal E$ up to $x$.

\noindent\emph{Type (ii).} For fixed $k$, the prime $r$ satisfies both $r<2^{k+1}$ and $r\leq x/2^k$. Hence the number of such $p\leq x$ is at most $\min(2^{k+1},x/2^k)$. Split according to the size of $2^k$:
$$
\sum_{2^k\leq\sqrt x}2^{k+1}\leq4\sqrt x,
\qquad
\sum_{2^k>\sqrt x}\frac x{2^k}\leq\frac{2x}{\sqrt x}=2\sqrt x .
$$
Both are geometric series, dominated by twice their largest term.

\noindent\emph{Type (iii).} For fixed $k$, we need $r\leq\sqrt{x/2^k}$. Hence the count is at most
$$
\sum_{k\geq1}\sqrt{x/2^k}=\sqrt x\sum_{k\geq1}2^{-k/2}=\frac{\sqrt x}{\sqrt2-1}.
$$
\noindent
\emph{Type (i)} contributes at most $P_0$. Altogether,
$$
\#\bigl(\mathcal E\cap[1,x]\bigr)\leq\sum_{2^k\leq\sqrt x}2^{k+1}+\sum_{2^k>\sqrt x}\frac x{2^k}+\sum_{k\geq1}\sqrt{x/2^k}+P_0\ll\sqrt x .
$$
Thus, every prime $p\leq x$ with $\Ns=0$ is in $\mathcal E$, or is a Fermat prime, or is a safe prime, or satisfies $p-1=2^krs$ with $p^{2/5}<r<s$. We count the last three types.

\emph{Fermat primes.} If $2^k+1\leq x$ then $k\leq\log_2x$, so there are $O(\log x)$ of them. (In fact $k$ must be a power of $2$, hence there are $O(\log\log x)$.)

\emph{Safe primes.} These are the primes $p=2r+1$ with $r$ prime. By  with $a=2$ and $X=x/2$, there are at most $2C\cdot(x/2)/(\log(x/2))^2=O\bigl(x/(\log x)^2\bigr)$ of them.

\emph{The case $p-1=2^krs$.} The primes $p\leq\sqrt x$ contribute at most $\sqrt x$, so assume $\sqrt x<p\leq x$. Then
\[
s>r>p^{2/5}>x^{1/5}.
\]
Fix $k\geq1$ and the prime $r$, and put $a=2^kr$ and $X=x/a$. Then $p=as+1\leq x$ means $s\leq X$, and both $s$ and $as+1$ are prime. Two estimates are needed.
\begin{itemize}
\item \emph{$\log X$ is comparable to $\log x$.} Since $s\leq X$ and $s>x^{1/5}$, we have $X>x^{1/5}$, so $\log X>\frac15\log x$ and $(\log X)^{-2}<25(\log x)^{-2}$.
\item \emph{The factor $a/\varphi(a)$ is bounded.} We have $\dfrac a{\varphi(a)}=\dfrac{2^kr}{2^{k-1}(r-1)}=\dfrac{2r}{r-1}\leq3$, since $r\geq3$.
\end{itemize}
Hence by Lemma \ref{lem:sieve}, for fixed $k$ and $r$,
$$
\#\{s\}\leq C\cdot3\cdot\frac{X}{(\log X)^2}\leq\frac{75\,C\,x}{2^kr\,(\log x)^2}.
$$
Now sum over $k\geq1$ and over the primes $r\in(x^{1/5},x]$. Using $\displaystyle\sum_{k\geq1}2^{-k}=1$ and Mertens' theorem,
$$
\sum_{x^{1/5}<r\leq x}\frac1r=\log\log x-\log\log x^{1/5}+o(1)=\log5+o(1),
$$
we get
$$
\#\{p\leq x:\ p-1=2^krs\}\leq\sqrt x+\frac{75\,C\,x}{(\log x)^2}\bigl(\log5+o(1)\bigr)=O\Bigl(\frac x{(\log x)^2}\Bigr).
$$
Thus, by adding the four contributions, we get
$$
\#\{p\leq x:\ \Ns=0\}\ll\sqrt x+\log x+\frac x{(\log x)^2}+\frac x{(\log x)^2}\ll\frac x{(\log x)^2}.  
$$
\end{proof}
\section{Proof of Theorem \ref{thm:fixedtypes}}\label{sec:fixedtypes}

\begin{proof}[Proof of Theorem \ref{thm:fixedtypes}(a)]
\emph{Existence for $p>49$.} Since $p-1$ is even, the least prime $q$ not dividing $p-1$ is odd. Every prime below $q$ divides $p-1$, and hence  the product of the primes below $q$ is at most $p-1<p$. If $q\geq11$, then $q=p_{j+1}$ with $j\geq4$, and Lemma \ref{lem:bonse} gives $q^2<p_1\cdots p_j<p$. If $q\in\{3,5,7\}$, then $q^2\leq49<p$. In both cases $m=q^2$ lies in $[9,p-1]$, is a quadratic residue, and satisfies $\gcd(m,p-1)=1$. By Theorem \ref{thm:transfer}(b), $g\equiv m^y=q^{2y}$ is a quadratic residue with $g^m\equiv m$. Moreover $g\not\equiv1$, since otherwise $m\equiv1\pmod p$, which is impossible for $9\leq m\leq p-1$.

\emph{Small primes.} For $p\leq49$, a direct check shows that a pair exists except for $p=3,5,13$. For $p=7$ the pair is $4^4\equiv4\pmod7$.

\emph{Counting.} Every quadratic residue $m\in[2,p-1]$ coprime to $p-1$ gives a pair with $g\neq1$ by Theorem \ref{thm:transfer}(b). There are $\Np-1$ such $m$, since $m=1$ is excluded.
\end{proof}

\begin{proof}[Proof of Theorem \ref{thm:fixedtypes}(b)]
By Theorem \ref{thm:LPS} there is a primitive root $m\in[1,p-1]$ coprime to $p-1$, and hence $\Nm\geq1$. Every quadratic non-residue $m$ coprime to $p-1$ gives, by Theorem \ref{thm:transfer}(b), a non-residue base $g$ with $g^m\equiv m$.
\end{proof}

\begin{proof}[Proof of Theorem \ref{thm:fixedtypes}(c)]
\emph{Non-existence.} If $p$ is a Fermat prime, there are no QNRNPs. If $p$ is a safe prime, the only QNRNP is $g=-1$. If $m$ is even, then $(-1)^m\equiv m$ forces $m\equiv1$, which contradicts $m$ being even for $m\in[1,p-1]$. If $m$ is odd, it forces $m\equiv-1$, that is, $m=p-1$, which is even. If $p=19$, the QNRNPs are $8$, $12$ and $18$, of orders $6$, $6$ and $2$. For $g=8$ the powers $8^k$, $0\leq k\leq5$, are $1,8,7,18,11,12$. A fixed point $m\in[1,18]$ with $m\equiv k\pmod6$ would need $m=8^k\bmod19$. The values $1,8,7,18,11,12$ are congruent to $1,2,1,0,5,0$ modulo $6$, which never equals $k$. The base $12\equiv8^{-1}$ has powers $1,12,11,18,7,8$, congruent to $1,0,5,0,1,2\neq k$. The base $18=-1$ is excluded as in the safe-prime case.

\emph{Existence.} Each of the $\Ns$ QNRNPs $m$ with $1<m<p-1$ and $\gcd(m,n)=1$ gives, by Theorem \ref{thm:transfer}(b), a QNRNP base $g$ with $g^m\equiv m$. The remaining statements follow from Theorem \ref{thm:QNRNP}.
\end{proof}

\section{Concluding remarks}\label{sec:remarks}

\begin{enumerate}[1.]
\item \emph{Class numbers.} For $d\in\{3,4,6\}$ the sums $T_p(d)$ can be expressed through class numbers by Berndt's formulas \cite{Berndt}. Hence $\Np$ and $\Nm$ are explicit in terms of class numbers whenever $p-1=2^a3^b$.
\item \emph{Fixed points that are not coprime to $p-1$.} Theorem \ref{thm:transfer}(a) also counts fixed points $m$ with $\gcd(m,p-1)=e>1$. These exist only when $m$ is an $e$-th power, and then for exactly $e$ bases. They account for the quadratic residue example $4^4\equiv4\pmod7$. 
\item \emph{General $q$.} All results for $\gcd(g,p-1)=1$ apply to the conditions $\gcd(g,(p-1)/q)=1$ of Theorem \ref{thm:CRST}.
\end{enumerate}

\end{document}